\documentclass[a4paper]{article}
\pdfoutput=1
\usepackage{graphicx,wrapfig}
\usepackage{lipsum}
\usepackage{amsmath,amssymb,mathrsfs}
\usepackage{hyperref}
\usepackage{url}
\usepackage{mathtools}
\usepackage{changepage}
\usepackage{multirow}
\usepackage{wrapfig}
\usepackage{subfig}
\usepackage{xcolor}
\usepackage{epsfig,enumerate,amsmath,amsfonts,amssymb,amsthm,mathrsfs,ifpdf}
\usepackage{indentfirst,relsize}
\usepackage{setspace,graphicx}
\usepackage{latexsym}
\usepackage[all]{xy}
\usepackage[usenames,dvipsnames]{pstricks}
\usepackage{pst-grad} 
\usepackage{pst-plot} 
\usepackage[margin = 2.50cm]{geometry}
\usepackage[T1]{fontenc}
\usepackage[utf8]{inputenc} 

\usepackage[linesnumbered,ruled,vlined]{algorithm2e}

\usepackage{color,soul}

\usepackage[colorinlistoftodos]{todonotes}

\usepackage{authblk} 

\usepackage{orcidlink}

\usepackage{enumitem}

\usepackage{tikz}

\newcommand{\HH}{\mathcal H}
\newcommand{\DD}{\mathcal D}
\newcommand{\FF}{\mathcal F}
\newcommand{\cl}{\operatorname{ch}}

\newcommand{\remove}[1]{}

\newtheorem{theorem}{Theorem}
\newtheorem{lemma}[theorem]{Lemma}
\newtheorem{proposition}[theorem]{Proposition}
\newtheorem{corollary}[theorem]{Corollary}

\newcounter{Case}[theorem]

\newcounter{Ca}[theorem]

\newcounter{NCa}[theorem]

\usepackage{xcolor}
\allowdisplaybreaks

\title{Clique-free partitions of square-free and diamond-free graphs}

\author[]{Kamal Santra \orcidlink{0009-0006-5997-1452} \footnote{kamal.7.2013@gmail.com, kamal.santra@iitg.ac.in}}
\affil[]{Department of Mathematics\\
	
	Indian Institute of Technology Guwahati\\
	
	Guwahati, 781039, Assam, India}
\date{}

\begin{document}

\maketitle
\begin{abstract}
	How many parts are needed to partition a graph into induced subgraphs with no $r$-clique? We answer this question up to a linear bound for square- and diamond-free graphs with finitely many additional forbidden induced subgraphs. Such a bound exists exactly when one of the forbidden graphs is a block graph of clique number at most $r$. Chaniotis established the necessary condition. We prove sufficiency for lists by embedding a prescribed block graph or finding a vertex that can be colored last. If each vertex of the forbidden block graph belongs to at most two blocks, the list bound exceeds $\lceil\omega/(r-1)\rceil$ by at most a constant. For $r\ge3$, forbidding an induced chain of four $r$-cliques gives equality. We also allow diamonds by excluding a fixed book and a fixed induced $K_{2,t}$. When the book has at least three pages and $t\ge3$, a forbidden block graph gives a linear list bound precisely when its complement is a forest. Finally, we show that the Pollyanna question of Chudnovsky et al. for square- and diamond-free graphs reduces to prime graphs of radius two and vertex-connectivity at least $c\sqrt{|V(G)|}$ for any fixed $0<c<1/\sqrt{2}$.
\end{abstract}
\noindent\textbf{Keywords:} Pollyanna class; Vertex partition; Block graph; Diamond-free graph; List coloring


\section{Introduction}
Chudnovsky et al. \cite[Problem~10.11]{ccdo} asked whether every hereditary $\chi$-bounded class of graphs with no induced square or diamond has a polynomial $\chi$-binding function. Here a square is a cycle of length four, a diamond is $K_4$ with one edge deleted, and a class is hereditary if it is closed under taking induced subgraphs. A binding function $f$ satisfies $\chi(G)\le f(\omega(G))$ on the class, where $\chi$ is the chromatic number and $\omega$ is the clique number. We take $f$ to be nondecreasing. In the terminology of \cite{ccdo}, the question asks whether the square- and diamond-free graphs form a \emph{Pollyanna class}. The assumption that a binding function exists matters. This class contains graphs of girth at least five and arbitrarily large chromatic number, all with clique number two \cite{erdosprob}.

A partition into sets of bounded clique number makes it possible to use $f$ at just one argument. For $r\ge2$, let $\chi_r(G)$ be the least number of colors needed to color $V(G)$ with no monochromatic $K_r$. In particular, $\chi_2(G)=\chi(G)$. If $G$ belongs to a hereditary class with binding function $f$, each color class can be properly colored with at most $f(r-1)$ colors. Choosing disjoint palettes gives $\chi(G)\le f(r-1)\chi_r(G)$. We therefore ask which additional induced subgraph exclusions force a bound on $\chi_r$ in terms of $\omega$.

All graphs are finite and simple. Unless stated otherwise, excluding a graph means excluding it as an induced subgraph.

\subsection*{Our contributions}
Write $\cl_r(G)$ for the least $q$ such that every assignment of a list of $q$ colors to each vertex admits a coloring with no monochromatic $K_r$. Taking all lists equal gives $\chi_r(G)\le\cl_r(G)$. Both parameters are zero on the empty graph. A clique of order $w$ needs at least $\lceil w/(r-1)\rceil$ colors, since each color occurs at most $r-1$ times.

A \emph{block graph} is a graph in which every block is a clique. We count bridges as blocks of order two and allow disconnected graphs and isolated vertices. For $s\ge2$, let $\DD_s$ consist of the diamond-free graphs with no induced $K_{2,s}$. Thus $\DD_2$ is the class in Problem~10.11. Given a family $\HH$, write $\DD_s(\HH)$ for the graphs in $\DD_s$ that contain no member of $\HH$. Our first theorem identifies the finite families $\HH$ for which the partition method succeeds.

\begin{theorem}\label{main}
	Fix $r,s\ge2$ and a finite family $\HH$ of nonempty graphs. The following are equivalent.
	\begin{enumerate}
		\item $\HH$ contains a block graph of clique number at most $r$.
		\item There is a constant $C$ such that $\cl_r(G)\le C\omega(G)$ for every $G\in\DD_s(\HH)$.
		\item There is a function $g$ such that $\chi_r(G)\le g(\omega(G))$ for every $G\in\DD_s(\HH)$.
	\end{enumerate}
	If the first condition fails, $\chi_r$ is unbounded already on the graphs in $\DD_s(\HH)$ of clique number exactly $r$.
\end{theorem}

The necessary condition is Chaniotis's \cite[Corollary~9.4]{chaniotis}, applied to $\HH$ together with the diamond and $K_{2,s}$. Neither of these two graphs is a block graph. For the converse, we prove a quantitative list bound. Its proof uses the fact that, when a new block is attached at $x$, each vertex already embedded elsewhere rules out at most $s-1$ maximal cliques through $x$.

\begin{theorem}\label{quant}
	Let $B$ be a connected block graph on $h\ge2$ vertices, let $r\ge\omega(B)$ with $r\ge2$, and let $s\ge2$. Every nonempty $B$-free graph $G\in\DD_s$ satisfies
	\[
	\cl_r(G)\ \le\ 1+(s-1)(h-2)
	\left\lfloor\frac{\omega(G)-1}{r-1}\right\rfloor .
	\]
	For fixed $B,r,s$, there is a polynomial-time algorithm which, given a graph in $\DD_s$ and lists of at least this size, returns either an induced copy of $B$ or a coloring from the lists with no monochromatic $K_r$.
\end{theorem}

The coefficient of $\omega$ can be reduced when few blocks meet at a vertex of $B$. If every vertex belongs to at most two blocks, Section~\ref{sec:local-lists} gives $\cl_r(G)\le\lceil\omega(G)/(r-1)\rceil+O_{B,s}(1)$. For example, forbid a chain of four $r$-cliques in $\DD_2$, where $r\ge3$. Theorem~\ref{fourchainexact} shows that the largest clique then determines the list partition number exactly. For a chain of length $k>4$, we prove the same equality when the host has no induced cycle of length between four and $k$. Without this restriction, the additive error can grow with $k$, even at clique number $r$. Section~\ref{sec:incidencebound} gives a different sufficient condition for equality, in terms of the incidence graph of the maximal cliques of order at least $r$.

Sections~\ref{sec:codegree} and~\ref{sec:linearity} allow diamonds. The two forbidden graphs there are a book of $s$ triangles sharing an edge and the biclique $K_{2,t}$. For $s,t\ge3$ and a fixed forbidden block graph $B$ with $\omega(B)\le r$, the resulting list bound is linear in $\omega$ exactly when $\overline B$ is a forest. Finally, Section~\ref{radsec} returns to Problem~10.11. We construct prime graphs of radius two and large vertex-connectivity that preserve the obstruction to polynomial $\chi$-boundedness.

\subsection*{Related work}
These partition numbers are instances of generalized graph coloring and generalized list coloring \cite{borowiecki, brown}. Chudnovsky et al. \cite{ccdo} use partitions into sets of bounded clique number to study Pollyanna classes. Chaniotis \cite[Theorem~9.3 and Corollary~9.4]{chaniotis} obtained the necessary condition in Theorem~\ref{main} using high-girth hypergraphs of large chromatic number \cite{eh}. His thesis also treats particular block graphs. Theorem~3.33 there bounds a form of clique degeneracy for broadleaved forests in terms of the largest balanced biclique subgraph. Theorem~3.34 gives a partition bound for bloomed cliques, with both the permitted clique size in a part and the number of parts depending on the biclique bound. These results are from joint work with LaGrange, Rundstr\"om and Spirkl reported in Chapter~11 of \cite{chaniotis}. In $\DD_s$ a $K_{t,t}$ subgraph with $t\ge s$ spans a clique, since a nonadjacent pair on either side would have at least $s$ common neighbors. Theorem~\ref{quant} allows every forbidden block graph $B$ and keeps $r$ fixed even as $\omega(G)$ grows.

For a fixed tree $T$, the proof of Nguyen and Oum's Theorem~1.8 \cite{nguyenoum} uses an average-degree bound of Fox et al. \cite{fox}. Applied to every induced subgraph, it gives a linear degeneracy bound for $(T,C_4)$-free graphs. Greedy coloring therefore gives a linear list-chromatic bound even when diamonds are allowed. On the smaller class $\DD_2$, Theorem~\ref{quant} gives the explicit bound $1+(|V(T)|-2)(\omega-1)$ for trees on at least two vertices. A forbidden block graph containing a triangle presents a different difficulty. All graphs of girth at least five avoid it, so it is the number of $K_r$-free parts that one can hope to bound.

Chen and Xu \cite{chenxu} prove linear-Pollyanna results for other pairs of exclusions, including the bull and the diamond. Rahimi and Mojdeh \cite{rahimi} study related exclusions involving cliques. Wang and Wu \cite[Theorem~3.1]{wangwu} obtain the exact list bound for $r\ge3$ on graphs with no wheel containing a triangle, together with an extension theorem for a precolored clique and vertex-dependent lists. We compare their hypothesis with the incidence condition in Section~\ref{sec:incidencebound}.

\section{Embedding a block graph}\label{embed}
Write $N(x)$ for the open neighborhood of a vertex $x$. Two facts about neighborhoods will be used throughout.

\begin{lemma}\label{local}
	Let $G\in\DD_s$ and $x\in V(G)$. The maximal cliques through $x$, with $x$ removed, are the components of $G[N(x)]$ when $x$ has positive degree, and each component is complete. Two nonadjacent vertices have at most $s-1$ common neighbors.
\end{lemma}
\begin{proof}
	An induced three-vertex path in $N(x)$ would form a diamond with $x$. A graph without an induced three-vertex path is a disjoint union of cliques, which proves the first assertion. If two nonadjacent vertices had adjacent common neighbors, the four vertices would form a diamond. Their common neighborhood is therefore independent. Any $s$ of its vertices, together with the original pair, would induce $K_{2,s}$.
\end{proof}

Fix $x$ and a second vertex $z$. When attaching a new clique at $x$, we want its other vertices to be distinct from $z$ and nonadjacent to $z$. If $xz$ is an edge, only the maximal clique containing that edge can violate this requirement, by Lemma~\ref{local}. If $xz$ is a nonedge, a maximal clique through $x$ can violate it only by containing a common neighbor of $x$ and $z$. Each common neighbor belongs to exactly one maximal clique through $x$. Thus at most $s-1$ choices are lost, whether or not $xz$ is an edge.

\begin{lemma}\label{embedding}
	Let $B,h,r,s$ be as in Theorem~\ref{quant}, and let $J$ be a nonempty graph in $\DD_s$. If every vertex of $J$ belongs to more than $(s-1)(h-2)$ maximal cliques of order at least $r$, then $J$ contains an induced copy of $B$. Any prescribed vertex of $B$ can be sent to any prescribed vertex of $J$.
\end{lemma}
\begin{proof}
	Start with the prescribed vertex. A connected block graph can be built from that vertex by attaching its blocks, one at a time, with each new block meeting the part already built at exactly one vertex. To see this, root the incidence tree of blocks and cutvertices at the prescribed cutvertex, or at the block containing the prescribed vertex if it is not a cutvertex. Visit parents before children. When the first block is attached, only the prescribed vertex has been embedded.
	
	Suppose the next block is to meet the current copy at $x$, identifying $x$ with its image. At least one vertex of $B$ has yet to be embedded, so there are at most $h-2$ previously embedded vertices other than $x$. By the observation after Lemma~\ref{local}, together they rule out at most $(s-1)(h-2)$ maximal cliques through $x$. Choose one of the remaining cliques of order at least $r$. If the new block has order $b$, take $b-1$ other vertices from this clique, which is possible since $b\le r$. They form the required clique with $x$ and have no edges to the rest of the current copy. The enlarged copy is induced. Repeating this step until the last block has been attached proves the lemma.
\end{proof}

\section{Coloring from lists}\label{lists}
\begin{proof}[Proof of Theorem~\ref{quant}]
	Put $d=(s-1)(h-2)$ and $\omega=\omega(G)$. In every nonempty induced subgraph of a $B$-free graph in $\DD_s$, Lemma~\ref{embedding} gives a vertex belonging to at most $d$ maximal cliques of order at least $r$. Delete such a vertex and continue. Clique sizes and maximality are always taken in the graph that remains at the time of the deletion.
	
	Color the vertices in reverse order of deletion. When $v$ is reinserted, the colored vertices are precisely those that remained immediately after $v$ was deleted. A color is unavailable at $v$ only if $r-1$ previously colored neighbors of that color form a clique. Those vertices together with $v$ lie in a maximal clique of order at least $r$ in the graph at the time of deletion. In any one such clique there are at most $\lfloor(\omega-1)/(r-1)\rfloor$ unavailable colors, because the sets of $r-1$ witnesses for distinct colors are disjoint. At most $d$ cliques have to be considered. A list of the stated size therefore contains an available color. Induction gives a coloring with no monochromatic $K_r$.
	
	For the algorithm, attempt the same deletions on the given graph. If the process stops with vertices left, the remaining graph satisfies the hypothesis of Lemma~\ref{embedding}. The embedding procedure finds the required copy in the remaining graph. If the process deletes the whole graph, reverse the order and use the lists as above. No prior test for an induced $B$ is needed.
	
	Here are implementation details for a direct polynomial bound. At each deletion stage, find the components of the neighborhood of each remaining vertex and record the ones with at least $r-1$ vertices for the chosen vertex. Lemma~\ref{local} identifies exactly the cliques needed for counting unavailable colors. With an adjacency matrix on $n$ vertices, finding all these components takes $O(n^3)$ time per stage. At reinsertion one can count the occurrences of each listed color in the recorded components. Only the first $1+d\lfloor(\omega-1)/(r-1)\rfloor$ entries of a list are needed. The clique number itself is one plus the largest component order over all neighborhoods when the graph has an edge, and is one for a nonempty edgeless graph. In the embedding branch, test candidate vertices for adjacency to the at most $h$ vertices already used. For fixed $B,r,s$ these procedures take $O(n^4)$ time altogether with unit-cost color comparisons.
\end{proof}

As a finite check on the two outputs of the algorithm, we tested the six patterns \(K_2,P_3,K_3,P_4,K_{1,3}\), and the two triangles sharing a vertex. The accompanying script considers all graphs up to isomorphism on at most seven vertices, together with three larger examples. For \(s\in\{2,3\}\) and \(\max\{2,\omega(B)\}\le r\le4\), there were 9,824 admissible instances. In 1,118 the deletion process stopped with a nonempty subgraph, and an independent search found the prescribed induced pattern in each one. For the 8,706 complete deletion orders the script checked the resulting colorings under three list assignments per order.

\begin{corollary}\label{transfer}
	Let $\FF$ be a hereditary class with binding function $f$, and let $B,h,r,s$ be as in Theorem~\ref{quant}. Every nonempty $B$-free graph $G\in\FF\cap\DD_s$ satisfies
	\[
	\chi(G)\ \le\ f(r-1)\left(1+(s-1)(h-2)
	\left\lfloor\frac{\omega(G)-1}{r-1}\right\rfloor\right).
	\]
\end{corollary}
\begin{proof}
	Apply Theorem~\ref{quant} with a common list at every vertex. Each color class induces a member of $\FF$ of clique number at most $r-1$. Color those induced subgraphs separately with disjoint palettes.
\end{proof}

For a connected block graph $B$ containing an edge, we may take $r=\omega(B)$. The same proof uses only the maximum chromatic number of induced subgraphs of $G$ having clique number at most $r-1$. In the terminology of \cite{ccdo}, this gives an $(r-1)$-strongly Pollyanna bound linear in the clique number. When $B$ is a tree, taking $r=2$ gives a bound on the ordinary list chromatic number itself. For example, when $s=2$ a graph excluding an induced $h$-vertex tree has list chromatic number at most $1+(h-2)(\omega-1)$ within the diamond- and square-free class.

\section{A local list bound and prescribed roots}\label{sec:local-lists}

The proof of Theorem~\ref{quant} discards a whole maximal clique as soon as it contains a vertex that would spoil the next attachment. If the maximal clique is large, there may still be room for the new block. Here we count how many vertices must be lost before an attachment becomes impossible.

Fix a connected block graph \(B\) with \(h\ge2\) vertices, an integer \(r\ge\max\{2,\omega(B)\}\), and a vertex at which to start its construction. Choose an order of its blocks as in Lemma~\ref{embedding}. Immediately before attaching block \(i\), let \(x_i\) be its attachment vertex and \(b_i\) its order. Among the blocks already attached, let \(a_i\) count those containing \(x_i\). Of the vertices already present, let \(u_i\) count those at distance two from \(x_i\) in the current copy, and let \(v_i\) count those at distance at least three. The first block has $a_i=u_i=v_i=0$. For integers \(k,p\ge0\), define
\[
F(k,p)=\max_i\left\{
a_i k+
\left\lfloor\frac{(s-2)u_i+(s-1)(v_i+p)}{r-b_i+1}\right\rfloor
\right\}.
\]
The second argument allows us to keep the copy anticomplete to a prescribed set of \(p\) vertices. For a vertex \(z\) of a graph \(J\), write \(\omega_J(z)\) for the largest order of a clique containing \(z\), counting the singleton, and put \(k_J(z)=\lfloor(\omega_J(z)-1)/(r-1)\rfloor\). Define the integer \(w_J(z)\) to be the sum of \(\lfloor(|C|-1)/(r-1)\rfloor\) over the maximal cliques \(C\) of \(J\) containing \(z\). Cliques of order less than \(r\) contribute zero.

\begin{lemma}\label{lem:root-budget}
	Let \(J\in\DD_s\), and let \(S\subseteq V(J)\) have at most \(p\) vertices. Suppose \(w_J(z)>F(k_J(z),p)\) at every \(z\) outside \(S\) having no neighbor in \(S\). Starting at any such vertex, one can embed \(B\) as an induced subgraph disjoint from and anticomplete to \(S\), sending the prescribed initial vertex to the chosen start.
\end{lemma}
\begin{proof}
	Consider step \(i\) of the construction, and write \(x\) for the image of \(x_i\). The already embedded neighbors of \(x_i\) lie in \(a_i\) blocks through \(x_i\). These blocks use distinct maximal cliques through their image \(x\), since vertices in different blocks meeting at \(x_i\) are nonadjacent. Discard those maximal cliques. Each costs at most \(k_J(x)\) in the sum \(w_J(x)\). Every neighbor of \(x\) in any other maximal clique through \(x\) misses all previously embedded neighbors of \(x\), by Lemma~\ref{local}.
	
	Call a vertex in one of the remaining cliques, other than \(x\), spoiled if it sees a vertex of \(S\) or a previously embedded nonneighbor of \(x\). Every such nonneighbor has at most \(s-1\) common neighbors with \(x\). For a vertex counted by \(u_i\), at least one of these common neighbors has already been embedded and lies in a discarded clique. Each vertex of \(S\) is a nonneighbor of \(x\) and can spoil at most \(s-1\) vertices. Altogether at most \(M=(s-2)u_i+(s-1)(v_i+p)\) vertices are spoiled. The remaining cliques through \(x\) are disjoint away from \(x\).
	
	If a remaining clique \(C\) of order \(m\ge r\) cannot supply \(b_i-1\) unspoiled vertices, at least \(m-b_i+1\) of its vertices are spoiled. Set \(j=\lfloor(m-1)/(r-1)\rfloor\). Since \(j\ge1\) and \(b_i\ge2\), one has \(m-b_i+1\ge j(r-1)-(b_i-2)\ge j(r-b_i+1)\). If every remaining clique failed, their total contribution to \(w_J(x)\) would therefore be at most \(\lfloor M/(r-b_i+1)\rfloor\). Together with the discarded cliques this would give \(w_J(x)\le F(k_J(x),p)\). Hence some clique supplies the required vertices. They are new, have the prescribed adjacencies to the current copy and miss \(S\). This proves the assertion by induction.
\end{proof}

\begin{theorem}\label{thm:local-list-budget}
	Every \(B\)-free graph \(G\in\DD_s\) can be colored without a monochromatic \(K_r\) from vertex lists satisfying \(|L(z)|\ge1+F(k_G(z),0)\) for every \(z\in V(G)\).
\end{theorem}
\begin{proof}
	Apply Lemma~\ref{lem:root-budget} with \(S=\varnothing\). In each nonempty induced subgraph \(J\) there is a vertex \(z\) with \(w_J(z)\le F(k_J(z),0)\), since otherwise \(J\) contains \(B\). Delete such a vertex, and color in reverse order. A maximal clique \(C\) through the returning vertex \(z\) forbids at most \(\lfloor(|C|-1)/(r-1)\rfloor\) colors. The total number forbidden is at most \(w_J(z)\). Since \(\omega_J(z)\le\omega_G(z)\) and \(F\) is nondecreasing in its first argument, at least one color in \(L(z)\) remains available.
\end{proof}

Let \(d_B\) be the largest number of blocks of \(B\) containing a common vertex. At each step there is still one new block to attach at \(x_i\), so \(a_i\le d_B-1\), and \(u_i+v_i\le h-2\). Theorem~\ref{thm:local-list-budget} gives the simpler uniform bound
\[
\cl_r(G)\le 1+(d_B-1)\left\lfloor\frac{\omega(G)-1}{r-1}\right\rfloor
+(s-1)(h-2).
\]
In particular, when each vertex of \(B\) belongs to at most two blocks, the difference between \(\cl_r(G)\) and the clique lower bound \(\lceil\omega(G)/(r-1)\rceil\) is at most \((s-1)(h-2)\) for every nonempty \(G\) under consideration. This includes a clique with smaller cliques attached at distinct vertices, as well as chains of arbitrary length. The same conclusion, with a constant depending on $B$ and $s$, holds when $B$ is disconnected. Arrange its components in a row and join each successive pair by a two-edge path with a fresh internal vertex. Choose distinct noncutvertices for the two attachments in every internal component of order at least two. Such a component has at least two noncutvertices, as one sees from its end blocks. An isolated vertex can serve as both attachments. The connected graph so obtained still has at most two blocks at any vertex, has clique number at most $r$, and contains $B$ as an induced subgraph. The single-vertex case is immediate.

For a chain of $\ell$ cliques of order $r$, one has $h=1+\ell(r-1)$, so the additive constant is at most $(s-1)(\ell(r-1)-1)$. Another special case gives equality already from the local bound. Suppose $B$ consists of a central clique with one pendant clique at each of some distinct vertices. Attach the central clique first. At each later attachment every previously embedded nonneighbor of the attachment vertex is at distance two from it. Thus $v_i=0$ and $a_i\le1$. When $s=2$, the formula gives $F(k,0)\le k$. Consequently every nonempty $B$-free host in $\DD_2$ attains the clique lower bound. For example, excluding the \emph{net}, a triangle with a private leaf at each vertex, gives $\cl_3(G)=\lceil\omega(G)/2\rceil$ in every nonempty net-free graph of $\DD_2$. This example also follows from the decomposition of Bougeret and Ochem \cite[Section~4.3]{bougeret}. In a diamond-, house- and net-free graph, each maximal clique of order at least three has at most two vertices with outside neighbors. Color all such attachment vertices first. At most two vertices in any one of the cliques can then have the same color, and the private vertices can be colored greedily. A house contains an induced square, so the decomposition applies here.

The reserved set in Lemma~\ref{lem:root-budget} also permits several separate copies to be prescribed in one graph.
\begin{corollary}\label{cor:rooted-packing}
	Let \(z_1,\ldots,z_m\) be distinct pairwise nonadjacent vertices of \(J\in\DD_s\), where \(m\ge1\). If \(w_J(z)>F(k_J(z),(m-1)h)\) at every vertex \(z\), then there are \(m\) pairwise disjoint, pairwise anticomplete induced copies of \(B\). The \(i\)-th copy sends the specified initial vertex of \(B\) to \(z_i\).
\end{corollary}
\begin{proof}
	When embedding the \(i\)-th copy, reserve all vertices of the completed copies and all the roots \(z_{i+1},\ldots,z_m\). This set has size \((i-1)h+m-i\le(m-1)h\). The root \(z_i\) misses the later roots by hypothesis and misses all earlier copies because it was reserved while constructing them. Lemma~\ref{lem:root-budget} now gives the next copy.
\end{proof}

We also tested the local rule directly. For the eight rooted block graphs in the accompanying verification code, the procedure completed 10,487 deletion orders and stopped on a nonempty induced subgraph in 1,793 cases. In the latter cases an independent induced-subgraph search verified the prescribed-root conclusion for each possible start, giving 9,116 checks. These counts concern the empty reserved set.

\section{Which finite exclusions suffice?}\label{necessity}
We recall why block graphs occur in the converse. A graph is chordal if it has no induced cycle of length at least four. A graph is a block graph exactly when it is chordal and diamond-free. For one direction, every cycle of a block graph is contained in a single block. For the other, in a chordal diamond-free graph every cycle spans a clique. This follows by induction on its length. A chord splits a cycle into two shorter cycles, each spanning a clique by induction. These cliques contain the two ends of the chord. Two cliques sharing an edge have a clique as their union in a diamond-free graph, since a nonadjacent pair in their union would complete a diamond with that edge. Now any two vertices of a 2-connected block lie on a common cycle and hence are adjacent. Bridges and isolated vertices also satisfy the definition.

Chaniotis \cite[Theorem~9.3]{chaniotis} proved that for every $r,k,\ell\ge2$ there is a diamond-free graph $J$ with $\omega(J)\le r$, $\chi_r(J)\ge k$, and no induced cycle of length between four and $\ell-1$. Its construction starts with a uniform hypergraph of large girth and chromatic number and makes every hyperedge a clique \cite{chaniotis,eh}. This is where the assumption that $\HH$ is finite enters the argument.

\begin{proof}[Proof of Theorem~\ref{main}]
	Suppose $\HH$ contains a block graph $B$ with $\omega(B)\le r$. If $B$ has one vertex, the class contains only the empty graph. If $B$ is connected and has at least two vertices, Theorem~\ref{quant} gives the required linear list bound. If $B$ is disconnected, add a new vertex and join it to one chosen vertex of each component. The resulting graph $B^+$ is connected, all the new edges are bridges, and $\omega(B^+)=\max\{2,\omega(B)\}\le r$. The original $B$ is induced in $B^+$. Thus every $B$-free graph is $B^+$-free, and Theorem~\ref{quant} applies with $h=|V(B)|+1$. This proves the second condition. The second implies the third by taking identical lists.
	
	Conversely, suppose $\HH$ has no block graph of clique number at most $r$. Choose $\ell$ greater than four and greater than the order of every member of $\HH$. For each $k\ge2$ choose $J$ as in Chaniotis's theorem. It is square- and diamond-free, so $J\in\DD_s$ for every $s\ge2$, since an induced $K_{2,s}$ contains an induced square. Every induced subgraph of $J$ on fewer than $\ell$ vertices is chordal and diamond-free, and is therefore a block graph of clique number at most $r$. Consequently $J$ avoids $\HH$. Since $\chi_r(J)\ge2$, the graph contains a $K_r$, so its clique number is exactly $r$. Letting $k$ increase disproves the third condition and gives the final assertion.
\end{proof}

The high-girth argument needs a common bound on the orders of the forbidden graphs. The following example shows why. Consider the class of all block graphs, specified inside $\DD_2$ by excluding all induced cycles of length at least five. It contains every block graph. Nevertheless, for every nonempty block graph $G$ we have $\cl_r(G)=\lceil\omega(G)/(r-1)\rceil$. To see the upper bound, repeatedly delete a vertex belonging to only one block in its component, taking a noncutvertex of a leaf block when necessary. Its remaining neighbors form a clique. On reinsertion at most $\lfloor(\omega(G)-1)/(r-1)\rfloor$ colors already occur $r-1$ times among those neighbors. A maximum clique with identical lists gives the matching lower bound.

\section{Exact bounds for chains of cliques}\label{sec:chains}
\subsection{Two and three cliques}
For $r\ge2$, let $W_r$ consist of two copies of $K_r$ meeting in one vertex, with no further edges. For this obstruction the bound has an exact form, even when induced squares are allowed.

\begin{proposition}\label{wind}
	For every nonempty diamond-free graph $G$ with no induced $W_r$, one has $\chi_r(G)=\cl_r(G)=\lceil\omega(G)/(r-1)\rceil$.
\end{proposition}
\begin{proof}
	In a diamond-free graph two distinct maximal cliques meet in at most one vertex. If two of order at least $r$ meet at $x$, their remainders lie in different components of $N(x)$. Choosing $r-1$ vertices from each remainder gives an induced $W_r$. Thus the maximal cliques of order at least $r$ are pairwise disjoint. Every $K_r$ lies in one of them.
	
	Write $q=\lceil\omega(G)/(r-1)\rceil$. In each of these disjoint cliques, choose colors successively from lists of size $q$, allowing each color to be used at most $r-1$ times. Before any choice there are at most $\omega(G)-1$ colored vertices in the clique, so fewer than $q$ colors have reached capacity. The remaining vertices of the graph lie in no $K_r$ and can be colored arbitrarily. Finally, a maximum clique needs $q$ colors even from a common palette.
\end{proof}

For $r=3$, the obstruction is the bowtie. More generally, in the notation of \cite[Problem~10.4]{ccdo}, the $(a,b)$-bowtie is a pair of cliques of orders $a+1$ and $b+1$ that share one vertex. Taking $r=1+\max\{a,b\}$, the graph $W_r$ contains that bowtie as an induced subgraph. Proposition~\ref{wind} therefore gives the same exact partition number for diamond-free $(a,b)$-bowtie-free graphs. For comparison, Chaniotis \cite[Theorem~3.36]{chaniotis} proves a polynomial partition bound for $(a,b)$-bowtie-free graphs without the diamond restriction, allowing a larger clique size in each part. For a forbidden block graph $B$ that is not a clique, arbitrarily large complete graphs remain $B$-free. Their partition number $\lceil\omega/(r-1)\rceil$ shows that the linear order of the general bound is best possible in that setting.

Square-freeness permits a larger obstruction in Proposition~\ref{wind}. Write $P^{[r]}_3$ for a chain of three $r$-cliques. Consecutive cliques meet in one vertex, the two intersections are distinct, and the chain has no further adjacencies. Thus $P^{[2]}_3=P_4$.

\begin{proposition}\label{chain}
	If $r\ge2$ and a nonempty graph $G\in\DD_2$ excludes $P^{[r]}_3$, then $\chi_r(G)=\cl_r(G)=\lceil\omega(G)/(r-1)\rceil$.
\end{proposition}
\begin{proof}
	Call a maximal clique large if it has order at least $r$, and call a vertex shared if it lies in at least two large cliques. Suppose a large clique $C$ contains two shared vertices $x,y$. Take large cliques $A\ne C$ through $x$ and $D\ne C$ through $y$. The maximal clique containing the edge $xy$ is unique, so $A\ne D$. Every vertex of $A\setminus\{x\}$ misses $C\setminus\{x\}$, and the analogous assertion holds for $D$. In particular $A$ and $D$ are disjoint, since a common vertex would see both $x$ and $y$. Any edge $uv$ from $A\setminus\{x\}$ to $D\setminus\{y\}$ would give the induced square $x,u,v,y$. We can therefore choose $r$ vertices in each of $A,C,D$, retaining $x$ and $y$ wherever they occur, to induce $P^{[r]}_3$. This proves that every large clique contains at most one shared vertex.
	
	Give each vertex a list of $q=\lceil\omega(G)/(r-1)\rceil$ colors. First choose any listed color at each shared vertex. Each large clique receives at most one such choice, and all its remaining vertices belong to that clique alone among the large cliques. Complete the coloring of each large clique independently, using the capacity argument in Proposition~\ref{wind}. Color the vertices in no large clique arbitrarily. The lower bound again follows from a maximum clique.
\end{proof}

For $r=2$ the corresponding equality already fails for a chain of four edges. The five-cycle excludes $P_5$ as an induced subgraph and has chromatic number three and clique number two.

\subsection{Longer chains of cliques}
For $k\ge4$, let $P^{[r]}_k$ be a chain of $k$ cliques of order $r$, with consecutive cliques sharing one vertex and no other intersections or adjacencies. For four blocks the square- and diamond-free hypotheses alone give the exact list number. More generally the same bound holds for $k$ blocks when induced cycles of lengths five through $k$ are also excluded.

\begin{theorem}\label{fourchainexact}
	Let $k\ge4$ and $r\ge2$. Let $G$ be a nonempty diamond-free graph with no induced $P^{[r]}_k$ and no induced cycle of length between four and $k$. If $r\ge3$, then $\cl_r(G)=\lceil\omega(G)/(r-1)\rceil$. If $r=2$, the list chromatic number equals $\omega(G)$, except that when $k$ is even and $G$ has a component isomorphic to $C_{k+1}$ it equals $\max\{3,\omega(G)\}$.
\end{theorem}

Call a maximal clique \emph{large} if it has at least $r$ vertices. Form the bipartite incidence graph $I$ of the large cliques and the vertices that belong to them. Small maximal cliques impose no restrictions on a $K_r$-free coloring. The next lemma describes the components of $I$ on which the clique constraints overlap cyclically.

\begin{lemma}\label{fourchainstructure}
	If $G$ satisfies the hypotheses of Theorem~\ref{fourchainexact}, then in every component of $I$ containing a cycle, all clique nodes have degree $r$ and all point nodes have degree at most $r$.
\end{lemma}
\begin{proof}
	It is useful to include the smaller maximal cliques temporarily. Let $J$ be the bipartite incidence graph of all maximal cliques of order at least two. We claim that $J$ contains no cycle of length at most $2k$. Each edge of $G$ belongs to a unique maximal clique, ruling out a four-cycle in $J$. Three points on an incidence six-cycle would form a triangle whose edges belong to different maximal cliques. Now consider a shortest incidence cycle of length $2j$, where $j\ge4$. Its $j$ point nodes induce a cycle in $G$. Indeed, a diagonal would place two nonconsecutive point nodes in a common maximal clique $L$. If $L$ lies on the incidence cycle, we obtain a chord of that cycle. Otherwise the path of length two through $L$ shortens it. Either alternative contradicts shortestness. Hence $j>k$.
	
	Consider a nonbacktracking walk $Q_1,a_1,Q_2,\ldots,a_{k-1},Q_k$ in $I$ starting at a clique node. The girth bound makes its nodes distinct. Two consecutive cliques share only their interface, and nonconsecutive cliques are disjoint. Any further common point would give a second path of length two between clique nodes, producing a cycle of length at most $2k$ in $J$. The stars in $J$ centered at $Q_1,\ldots,Q_k$, with all their point nodes retained, therefore form a tree $T$. Its diameter is $2k$. The pairs at that distance have one point in $Q_1\setminus\{a_1\}$ and one in $Q_k\setminus\{a_{k-1}\}$.
	
	If two points of $T$ are adjacent in $G$ without belonging to a common $Q_i$, their common maximal clique lies outside $T$. The path of length two through that clique and the path in $T$ give a cycle in $J$. Since the cycle must have length greater than $2k$, the path in $T$ has length $2k$. Thus the only possible extra edges are between the two end cliques away from their interfaces. At most one such edge exists. An exterior vertex sees at most one point of a maximal clique, and two independent edges between disjoint cliques would form an induced square. If there is no extra edge, select $r$ points in each clique, retaining all interfaces, to obtain an induced $P^{[r]}_k$. The same is possible when $|Q_1|>r$, by omitting the endpoint of the extra edge in $Q_1$. Consequently every such walk starts at an $r$-clique and requires an extra edge between its ends.
	
	From any clique node in a cyclic component there is a nonbacktracking walk of this length. Follow a shortest path to a cycle and then continue around it. Thus all large cliques in this component have size $r$. From any point $a$ in this component, likewise start a nonbacktracking walk $a,Q_2,a_2,\ldots,a_{k-1},Q_k$. For each large clique $A\ne Q_2$ through $a$, prepend $A$ to this walk. Its extra edge has endpoints $x_A\in A\setminus\{a\}$ and $y_A\in Q_k\setminus\{a_{k-1}\}$. All the $x_A$ are distinct. The points $a$ and $y_A$ are nonadjacent, since they share none of the chosen cliques and $a$ is an interface. If two choices gave the same $y_A$, that point and $a$ would have two common neighbors, impossible in a square- and diamond-free graph. There are only $r-1$ choices for $y_A$, giving degree at most $r$ at $a$.
\end{proof}

The remaining ingredient is a two-list coloring result for uniform hypergraphs. We record the deduction because the case $r=3$ uses a recent theorem about configurations.

\begin{lemma}\label{listsign}
	Let $r\ge3$ and let $\mathcal A$ be a finite $r$-uniform hypergraph of maximum vertex degree at most $r$. If $r=3$, assume in addition that its incidence graph has girth greater than six. From lists of two colors one can color its vertices so that no hyperedge is monochromatic.
\end{lemma}
\begin{proof}
	Work in one connected incidence component with at least one hyperedge. Any $j$ hyperedges have at least $j$ vertices in their union, by counting incidences. Hall's theorem gives distinct representatives $v_E\in E$, one for each hyperedge $E$.
	
	Suppose first that some vertex is unmatched. Draw an arc from $v_E$ to every other vertex of $E$. Each representative has outdegree $r-1$ and indegree at most $r-1$. Every vertex can reach an unmatched vertex. Indeed, a terminal strongly connected component consisting only of representatives would contain all $r-1$ arcs leaving each of its vertices. Summing the indegrees shows that no arc can enter it either, contrary to connectedness and the existence of an unmatched vertex. At each representative retain the first arc of a shortest path to an unmatched vertex. Distances decrease along the retained arcs, and their underlying edges form a forest, with one sink per component. A proper coloring of this forest from the lists gives different colors to two vertices of every hyperedge.
	
	If every vertex is matched, then counting incidences gives degree $r$ at every vertex. For $r\ge4$ the result is the regular uniform case of Cherkashin and Gordeev \cite{cherkashindeg}. For $r=3$, the incidence graph is cubic and bipartite. Its girth excludes repeated point pairs and triangles of three distinct hyperedges, so the component is a triangle-free $3$-configuration. Choi, Kwon and Park \cite{choidet} prove that every such configuration has a blocking set, that is, a set meeting every hyperedge whose complement also meets every hyperedge. Coloring the two sets differently gives an ordinary two-coloring. Assign each hyperedge to its representative. No point is assigned more than one hyperedge, so the orientation theorem of Cherkashin and Gordeev \cite[Theorem~5]{cherkashindeg} gives two-choosability.
\end{proof}

\begin{proof}[Proof of Theorem~\ref{fourchainexact}]
	Put $q=\lceil\omega(G)/(r-1)\rceil$. A maximum clique with identical lists gives the lower bound $q$. In a tree component of $I$, process the large cliques in order of increasing distance from an arbitrary root clique. Each new clique has at most one precolored point, namely its interface with its parent. Complete its coloring from lists of size $q$, avoiding any color already used $r-1$ times on that clique. Before coloring any point, at most $\omega(G)-1$ points of its clique have received a color, so at most $q-1$ colors are unavailable.
	
	For $r\ge3$, every cyclic component meets the hypotheses of Lemma~\ref{listsign} by Lemma~\ref{fourchainstructure} and the girth bound on $I$. Such a component contains a clique node representing an $r$-clique of $G$, so $q\ge2$ whenever it occurs. Color these components separately, and assign arbitrary listed colors to points lying in no large clique.
	
	For $r=2$, every edge of $G$ is in a large clique. In a cyclic incidence component the large cliques have size two, and each point is in at most two of them. The corresponding component of $G$ is therefore a cycle. Its length exceeds $k$, and a cycle of length at least $k+2$ contains an induced $P_{k+1}=P^{[2]}_k$. Only $C_{k+1}$ remains. An even cycle is two-choosable. If all lists agree, alternate the two colors. Otherwise give a vertex a listed color absent from the list of its predecessor, and proceed around the cycle greedily. An odd cycle has list chromatic number three by the usual lower bound and greedy coloring from three colors. All other components are covered by the tree argument.
\end{proof}

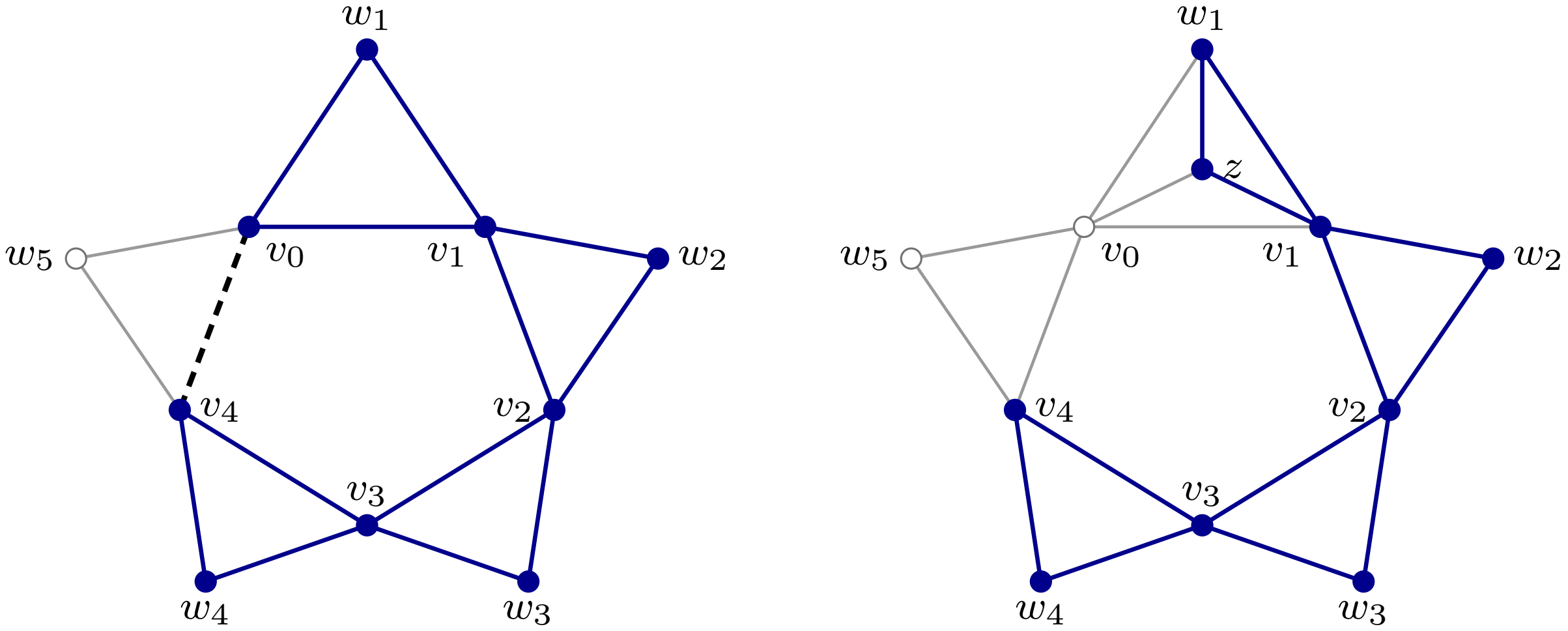
\begin{figure}[htbp]
	\centering
	\begingroup
	\newcommand{\pentagonpanel}[1]{%
		\begin{tikzpicture}[x=1cm,y=1cm,
			kept/.style={draw=blue!55!black,line width=.85pt},
			unused/.style={draw=black!40,line width=.6pt},
			selected/.style={circle,draw=blue!55!black,fill=blue!55!black,
				inner sep=0pt,minimum size=4pt},
			omitted/.style={circle,draw=black!55,fill=white,
				inner sep=0pt,minimum size=4pt},
			every label/.style={font=\footnotesize,inner sep=1.5pt}]
			\coordinate (v0) at (-.82,.75);
			\coordinate (v1) at (.82,.75);
			\coordinate (v2) at (1.30,-.52);
			\coordinate (v3) at (0,-1.32);
			\coordinate (v4) at (-1.30,-.52);
			\coordinate (w1) at (0,1.98);
			\coordinate (w2) at (2.02,.53);
			\coordinate (w3) at (1.12,-1.71);
			\coordinate (w4) at (-1.12,-1.71);
			\coordinate (w5) at (-2.02,.53);
			\coordinate (z) at (0,1.15);
			\draw[kept] (v1)--(v2)--(w2)--cycle
			(v2)--(v3)--(w3)--cycle
			(v3)--(v4)--(w4)--cycle;
			\draw[unused] (v4)--(w5)--(v0);
			\ifnum#1=0
			\draw[kept] (v0)--(v1)--(w1)--cycle;
			\draw[draw=black,densely dashed,line width=1.1pt] (v4)--(v0);
			\node[selected,label=below right:$v_0$] at (v0) {};
			\else
			\draw[unused] (v4)--(v0)--(v1) (w1)--(v0)--(z);
			\draw[kept] (v1)--(w1)--(z)--cycle;
			\node[omitted,label=below right:$v_0$] at (v0) {};
			\node[selected,label=right:$z$] at (z) {};
			\fi
			\node[selected,label=below left:$v_1$] at (v1) {};
			\node[selected,label=left:$v_2$] at (v2) {};
			\node[selected,label=above:$v_3$] at (v3) {};
			\node[selected,label=right:$v_4$] at (v4) {};
			\node[selected,label=above:$w_1$] at (w1) {};
			\node[selected,label=right:$w_2$] at (w2) {};
			\node[selected,label=below:$w_3$] at (w3) {};
			\node[selected,label=below:$w_4$] at (w4) {};
			\node[omitted,label=left:$w_5$] at (w5) {};
	\end{tikzpicture}}
	\begin{minipage}[t]{.47\linewidth}
		\centering\resizebox{\linewidth}{!}{\pentagonpanel{0}}\\[2pt]
		{\small (a) Five triangles}
	\end{minipage}\hfill
	\begin{minipage}[t]{.47\linewidth}
		\centering\resizebox{\linewidth}{!}{\pentagonpanel{1}}\\[2pt]
		{\small (b) The first triangle enlarged}
	\end{minipage}
	\endgroup
	\caption{Put $v_5=v_0$ and $Q_i=\{v_{i-1},w_i,v_i\}$ for $1\le i\le5$.
		In (a) every triangle is a $Q_i$. Four triangles forming a chain would
		have to be four consecutive ones, say $Q_1,\ldots,Q_4$. Their union
		contains the dashed edge $v_4v_0$ of $Q_5$, joining the two end
		triangles. In (b) the extra vertex $z$ is complete to $Q_1$. The filled
		vertices now induce a chain with triangles
		$\{w_1,z,v_1\},Q_2,Q_3,Q_4$. Omitting $v_0$ removes the closing edge.}
	\label{fig:pentagonchain}
\end{figure}

For a finite check with $r=3$, the accompanying script verifies all $3^{10}=59{,}049$ assignments of two-element lists from a three-color palette on the pentagon of triangles in Figure~\ref{fig:pentagonchain}(a). As a check on the girth hypothesis of Lemma~\ref{listsign}, it also tests the Fano plane. Its incidence graph has girth six, and exactly the three constant assignments fail among the $3^7$ two-list assignments from the same palette.

For $r=2$ and $k=4$, the graph structure in this proof also follows from the earlier decomposition of $(C_4,P_5)$-free graphs by Fouquet, Giakoumakis, Maire and Thuillier \cite[Theorem~3.2]{fouquet}. In a connected graph in their class a five-cycle belongs to a homogeneous expansion of the cycle by cliques. Diamond-freeness forces each of these cliques to have one vertex, and rules out an outside vertex complete to the cycle. Thus a component containing a five-cycle is the five-cycle itself. Every other component here is chordal and hence can be colored from lists of size $\omega$ by a perfect elimination ordering.

Figure~\ref{fig:pentagonchain} illustrates why the size of each end clique matters in Lemma~\ref{fourchainstructure}. It also gives a cyclic incidence component to which the lemma applies.

\subsection{How the additive term depends on chain length}
Section~\ref{sec:local-lists} bounds the additive error for every fixed chain. To see why that bound must depend on the length, we use a quantitative high-girth construction of Bohman, Frieze and Mubayi \cite{bfm}. High-girth hypergraphs with large chromatic number go back to Erd{\H o}s and Hajnal \cite{eh} and Erd{\H o}s and Lov\'asz \cite{erdoslovasz}.

\begin{corollary}\label{prop:chain-growth}
	For each fixed $r\ge2$ there is a constant $c_r>0$ such that, for every sufficiently large $\ell$, some $P^{[r]}_\ell$-free graph $G\in\DD_2$ has $\omega(G)=r$ and
	\[
	\chi_r(G)-\left\lceil\frac{\omega(G)}{r-1}\right\rceil
	\ \ge\ c_r\left(\frac{\ell}{(\log\ell)^3}\right)^{1/(3r-4)} .
	\]
\end{corollary}
\begin{proof}
	We first spell out the specialization of \cite[Section~2, proof of Theorem~4, in particular (8)]{bfm} that we need. In an $r$-uniform hypergraph forbid each pair of edges sharing $h$ vertices for $2\le h\le r-1$, together with the loose triangle and loose four-cycle. A loose $j$-cycle consists of $j$ edges meeting successively in $j$ distinct single vertices, with no further intersections. The first exclusions make the hypergraph linear. In a linear hypergraph a shortest cycle in the incidence graph gives a loose cycle on the hyperedge side, since an extra intersection would shorten the incidence cycle. Thus the incidence graph has girth at least ten.
	
	For a forbidden hypergraph $D$, the density used in \cite{bfm} is the maximum of $(|E(D')|-1)/(|V(D')|-r)$ over subhypergraphs $D'$ with at least two edges. A pair intersecting in $h$ vertices has density $1/(r-h)$. A loose $j$-cycle has density $(j-1)/(j(r-1)-r)$, attained on the whole cycle. Every proper selection of at least two of its edges is a union of loose paths, with at least $e(r-1)+1$ vertices when it has $e$ edges. The least density $\rho$ among the forbidden hypergraphs is consequently that of the loose four-cycle, with $1/\rho=r-1-1/3$. For $r=2$ the forbidden family consists just of the triangle and the four-cycle, and the same calculation applies.
	
	Bohman, Frieze and Mubayi construct, for each sufficiently large $n$, a hypergraph $\mathcal A$ on $n$ points avoiding this family. Their estimate (8), with edge probability proportional to $n^{-1/\rho}$, gives
	$\alpha(\mathcal A)\le t=C_r n^{1-1/(3(r-1))}(\log n)^{1/(r-1)}$.
	Here an independent set of the hypergraph is a set containing no whole hyperedge.
	
	Let $G$ have the same points, with two joined when they lie in a common hyperedge. Every triangle belongs to one hyperedge, since three different hyperedges on its sides would form a loose triangle. As each pair lies in at most one hyperedge, every clique with at least two vertices lies in one hyperedge. This rules out diamonds, and an induced square would yield a cycle of length eight in the incidence graph. For large $n$ we have $t<n$, so at least one hyperedge exists and $\omega(G)=r$. Every $K_r$-free color class is independent in $\mathcal A$, whence $\chi_r(G)\ge n/t$.
	
	A chain of $\ell$ cliques contains an induced path on $\ell+1$ vertices. Take the successive intersections and one further vertex from each end. It therefore contains a graph-independent set of size at least $\lceil(\ell+1)/2\rceil$. Every graph-independent set in $G$ is also independent in $\mathcal A$. Choose
	\[
	n=\left\lfloor a_r\frac{\ell^{(3r-3)/(3r-4)}}{(\log\ell)^{3/(3r-4)}}\right\rfloor
	\]
	with $a_r>0$ sufficiently small. Substitution in the bound on $t$ gives $t\le\ell/2$ for all sufficiently large $\ell$. Thus $G$ excludes the chain and $\chi_r(G)\ge 2n/\ell$. The clique lower bound here is two. Subtracting it and decreasing the constant gives the assertion.
\end{proof}

\section{The clique bound and the incidence graph}\label{sec:incidencebound}

Fix $r\ge3$. Let $I_r(G)$ be the bipartite incidence graph of the maximal cliques of order at least $r$ and the vertices they contain. We call the former \emph{clique nodes} and the latter \emph{points}. For $v\in V(G)$, let $m_r(v)$ be the largest order of such a clique containing $v$, or zero if there is none. Give each vertex a nonempty list $L(v)$ with $(r-1)|L(v)|\ge m_r(v)$. On any subset of one large clique we may prescribe colors from the lists, using each color at most $r-1$ times.

Wang and Wu proved a local list-extension theorem for graphs with no wheel containing a triangle. Their Theorem~3.1 allows a precolored clique and a separate capacity for each color~\cite{wangwu}. There is also an edge-coloring result relevant here. If every point belongs to at most two large cliques, represent a shared point by an edge between its two cliques and a private point by a pendant edge at its clique. A $K_r$-free list coloring then amounts to an edge coloring in which each color occurs at most $r-1$ times at each vertex. In the absence of prescriptions, Hilton, Slivnik and Stirling~\cite{hilton} give the same local list bound whenever $r-1$ is even or the representing graph is bipartite. The obstruction below allows a point to belong to any number of large cliques.

\begin{theorem}\label{thm:incidenceobstruction}
	Let $G$ be diamond-free. If the prescribed colors cannot be extended to a $K_r$-free coloring from the lists, some block of $I_r(G)$ contains a connected simple minor $J$. Each branch set is a star centered at a distinct clique node, possibly consisting of the center alone. Every vertex of $J$ has degree at least $r$, with at most one exception, whose degree is at least two. If $G$ is also square-free, then $J$ has girth at least five and at least $1+r^2$ vertices.
\end{theorem}

\begin{proof}
	Put $d=r-1$. If there are no large cliques, any choice from the lists works. Otherwise, choose a large clique containing the prescribed points as the root, choosing any large clique if there are no prescriptions. Repeatedly remove a nonroot clique $C$ whenever at most $d$ of its points also belong to another remaining clique.
	
	Suppose only the root remains. Complete its precoloring, then restore the removed cliques in reverse order. When $C$ is restored, at most $d$ of its points have colors, so no color exceeds its capacity in $C$. Both on the root and on each restored clique, color the remaining points one at a time. If every color in $L(v)$ already occurred $d$ times in the current clique $C$, at least $d|L(v)|\ge |C|$ points of $C-v$ would be colored. Some listed color therefore remains available. Each newly colored point belongs only to the current clique among those already restored. This gives the required extension, since every $r$-clique belongs to a large clique and all other vertices can take any listed color.
	
	If the extension fails, some nonroot clique consequently survives. In the remaining incidence graph, retain only points that belong to at least two surviving cliques. Each remaining point has degree at least two, and each nonroot clique node has degree at least $r$. Choose a component containing a nonroot clique. If the component has a single block, take that block as $D$. Otherwise take an end block $D$ whose interior omits the root clique. Such an end block exists since a connected graph with several blocks has at least two end blocks with disjoint interiors. The block $D$ cannot be a bridge. In the end-block case its interior endpoint would have degree one in the component, and in the single-block case at least one of its endpoints would have degree one away from the root. Every node of $D$ thus has degree at least two in $D$. All clique nodes retain degree at least $r$, except possibly the cutvertex of the end block or, in the single-block case, the root itself. The block $D$ lies in a block of $I_r(G)$.
	
	Assign each point of $D$ to one incident clique node and contract the corresponding edge. The branch sets are disjoint stars. In the resulting connected graph $J$, a point joins its assigned clique to every other incident clique of $D$. Distinct maximal cliques in a diamond-free graph share at most one point, so these edges are all distinct. Each point on a clique node supplies at least one neighbor of that node, and different points supply different neighbors. This proves the degree bounds.
	
	Now suppose $G$ is square-free. The incidence graph has girth at least ten. An incidence four-cycle would give two maximal cliques sharing an edge. A six-cycle would give a triangle whose three edges belong to different maximal cliques. On an incidence eight-cycle the four points would form either an induced square or a cycle with a diagonal, which again gives a triangle with edges in different maximal cliques.
	
	Label each edge of $J$ by the point that supplied it. Edges with the same label form a star, so a simple cycle in $J$ uses at most two of them, consecutively. For each run of one label on the cycle, join its ends through the corresponding point in $D$. This gives a simple cycle in $D$ of at most twice the original length, since no label or retained clique node is repeated. Hence $J$ has girth at least five.
	
	If a vertex of $J$ has degree below $r$, choose $u$ at distance two from it. Such a vertex exists because $J$ is triangle-free and has minimum degree at least two. Otherwise choose any $u$. Both $u$ and its neighbors have degree at least $r$. Neither triangles nor four-cycles can occur, so the first two distance levels around $u$, together with $u$ itself, contain at least $1+r+r(r-1)=1+r^2$ vertices.
\end{proof}

\begin{corollary}\label{cor:incidencebounds}
	Let $G$ be a nonempty diamond-free graph and let $r\ge3$. Under any of the following conditions the local list extension above holds and $\chi_r(G)=\cl_r(G)=\lceil\omega(G)/(r-1)\rceil$.
	\begin{enumerate}
		\item $I_r(G)$ has treewidth at most $r-1$. In particular, it suffices that every block is a bridge or a cycle, or more generally that $I_r(G)$ is series-parallel.
		\item $G$ is square-free and every block of $I_r(G)$ has cycle rank strictly less than $1+(r-2)r^2/2$.
		\item $G$ is square-free, $r\ge4$, and $I_r(G)$ has Euler genus strictly less than $((3r-10)r^2+16)/10$. In particular, planar incidence suffices for every $r\ge4$.
	\end{enumerate}
\end{corollary}

\begin{proof}
	A graph with at least two vertices and treewidth at most $r-1$ has at least two vertices of degree at most $r-1$. To see this, take a tree decomposition of width at most $r-1$ and repeatedly contract an edge whenever one of its bags contains the other, keeping the larger bag. If only one bag remains, the graph has at most $r$ vertices. Otherwise each of two distinct leaf bags contains a vertex appearing nowhere else, and all its neighbors lie in that bag. Since treewidth is minor-monotone, the first condition rules out the minor in Theorem~\ref{thm:incidenceobstruction}.
	
	For the remaining conditions let $J$ be that minor, with $n$ vertices and $e$ edges. The theorem gives $n\ge1+r^2$ and $2e\ge r(n-1)+2$. Its cycle rank $e-n+1$ is therefore at least $1+(r-2)(n-1)/2$. Since taking a connected minor cannot increase cycle rank, this contradicts the second condition.
	
	Write $\gamma$ for the Euler genus of $J$. In a cellular embedding of minimum Euler genus every facial walk has length at least five. Indeed, minimum degree two prevents immediate backtracking, and $J$ has girth at least five. Counting face lengths and applying Euler's formula gives $3e\le5(n-2+\gamma)$. The degree bound now yields $10\gamma\ge(3r-10)n+26-3r$. For $r\ge4$ we may substitute $n\ge1+r^2$ to obtain $\gamma\ge((3r-10)r^2+16)/10$. Euler genus is minor-monotone, so the third condition also rules out $J$. In each case, uniform lists give the claimed upper bound, and a maximum clique gives equality.
\end{proof}

For $r=3$, the cycle-rank condition permits five independent cycles per block. It can hold even when the graph contains a wheel with a triangle. To see this, start with a seven-cycle $v_0,\ldots,v_6$ and add a vertex adjacent precisely to $v_0,v_1,v_4$. Enlarge the resulting triangle to an $r$-clique with new vertices. Independently enlarge each remaining maximal edge to an $r$-clique in the same way. The cyclic gaps between consecutive neighbors of the center have lengths $1,3,3$, so the original graph contains neither a square nor a diamond. Each new vertex is simplicial and hence lies in no induced square. Every edge belongs to a unique maximal clique, so the enlarged graph is still diamond-free. Deleting the private points from its incidence graph leaves three internally disjoint paths from the clique node of the original triangle to the point $v_4$. Its cycle rank is two, and the seven-cycle together with its center still induces a wheel containing a triangle.

\section{Common neighborhoods and Ramsey bounds}\label{sec:codegree}
The embedding argument also applies when diamonds are allowed. For a graph $G$ on at least two vertices, put $d_2(G)=\max_{x\ne y}|N(x)\cap N(y)|$, and put $d_2(G)=0$ otherwise. This parameter bounds how many neighbors of an attachment vertex a previously embedded vertex can rule out.

\begin{theorem}\label{thm:codegree}
	Let $B$ be a connected block graph on $h\ge2$ vertices and let $r\ge\max\{2,\omega(B)\}$. Every nonempty $B$-free graph $G$ satisfies
	\[
	\cl_r(G)\le 1+(h-2)(d_2(G)+1).
	\]
	For fixed $B$ there is a polynomial-time algorithm that, given a graph and lists of at least this size, returns an induced copy of $B$ or a coloring from the lists with no monochromatic $K_r$.
\end{theorem}
\begin{proof}
	Start with a nonempty induced subgraph $J$ and try to embed $B$, one block at a time, as in Lemma~\ref{embedding}. Suppose that a block of order $b$ must meet the current copy $S$ at $x$. A new point in this block must be adjacent to $x$ and must avoid $N_J[y]$ for every $y\in S\setminus\{x\}$, where $N_J[y]=N_J(y)\cup\{y\}$. Let $X$ be the set of neighbors of $x$ ruled out in this way. Each $y$ rules out at most $d_2(G)$ common neighbors, together with $y$ itself if $xy$ is an edge. Since at most $h-2$ such vertices have been embedded, $|X|\le(h-2)(d_2(G)+1)$.
	
	Any $(b-1)$-clique in $N_J(x)\setminus X$ extends the copy. If no such clique exists, every $(r-1)$-clique in $N_J(x)$ meets $X$, because $b\le r$. In this case record $X$, delete $x$, and start again. Either an attempt finds $B$, or all vertices are eventually deleted. In the latter case, color them in reverse order of deletion. At $x$, choose a listed color absent from $X$. Each $(r-1)$-clique among the already colored neighbors of $x$ contains a vertex of $X$, so the choice creates no monochromatic $K_r$. For fixed $B$, testing all sets of $b-1$ vertices at each step takes polynomial time.
\end{proof}

In $\DD_s$, the common neighbors of the ends of an edge form a clique of order at most $\omega(G)-2$, and a nonadjacent pair has at most $s-1$ common neighbors. Thus Theorem~\ref{thm:codegree} already gives the qualitative linear bound in Theorem~\ref{main}, using the same connected extension for a disconnected forbidden block graph. The block-by-block count in Section~\ref{sec:local-lists} gives finer constants, including a bounded additive error for chain exclusions.

Write $P^{\mathrm{book}}_s$ for the graph consisting of $s$ triangles with a common edge and no other edges. For $s,t\ge2$, let $\mathcal A_{s,t}$ consist of the graphs excluding both $P^{\mathrm{book}}_s$ and $K_{2,t}$ as induced subgraphs. We have $\mathcal A_{2,t}=\DD_t$. For $s\ge3$ the inclusion $\DD_t\subseteq\mathcal A_{s,t}$ is strict, as witnessed by the diamond. Write $R(q,k)$ for the least order forcing an independent set of size $q$ or a clique of size $k$.

A direct Ramsey estimate on a common neighborhood would use the larger of $s$ and $t$. To obtain the smaller parameter, we partition the complement of the neighborhood around a maximum clique. For $m=2$, the case excluding $K_m\cup K_2$ uses the same maximum-clique partition as Wagon's proof that $\chi(F)\le\binom{\omega(F)+1}{2}$ for $2K_2$-free graphs \cite{wagon}. For $2\le m\le d$ let $c_{m,m}=1$, and for $m<d$ put
\[
c_{m,d}=\sum_{j=1}^{m-1}\binom{d-1}{j}+(d-1)\binom{d-1}{m}.
\]

\begin{lemma}\label{lem:ramseyparts}
	Suppose $\omega(F)<d$. If $F$ excludes $K_m\cup K_2$ or excludes $K_m\cup\overline{K_2}$, then $V(F)$ can be partitioned into at most $c_{m,d}$ sets, each inducing a graph of clique number less than $m$. Here the unions are disjoint with no edges between components.
\end{lemma}
\begin{proof}
	If $\omega(F)<m$, take one part. Otherwise let $Q$ be a maximum clique, of order $p$ with $m\le p<d$. For every vertex $v$ put $S(v)=Q\setminus N_F(v)$. This set is nonempty by maximality of $Q$, and $S(v)=\{v\}$ when $v\in Q$. For each $S$ with $1\le |S|<m$, the vertices with $S(v)=S$ induce a graph of clique number at most $|S|$, since any larger clique together with $Q\setminus S$ would have order greater than $p$.
	
	Assign each remaining vertex $v$ to some $m$-subset $T$ of $S(v)$. The vertices assigned to $T$ are anticomplete to the clique $T$. They form a stable set if $K_m\cup K_2$ is excluded and a clique if $K_m\cup\overline{K_2}$ is excluded. In either case they can be partitioned into at most $p$ stable sets. Counting the choices of $S$ and $T$ proves the bound.
\end{proof}

\begin{corollary}\label{cor:books}
	Let $B,h,r$ be as in Theorem~\ref{thm:codegree}, let $s,t\ge2$, and put $m=\min\{s,t\}$ and $d=\max\{s,t\}$. Every nonempty $B$-free graph $G\in\mathcal A_{s,t}$ satisfies
	\[
	\cl_r(G)\le 1+(h-2)c_{m,d}R(m,\omega(G)+1).
	\]
	More generally, for a fixed finite family $\HH$ of nonempty graphs, $\chi_r$ is bounded in terms of $\omega$ on the $\HH$-free graphs of $\mathcal A_{s,t}$ if and only if $\HH$ contains a block graph of clique number at most $r$. In that case $\cl_r$ has a polynomial bound in $\omega$ of degree at most $m-1$. In particular, the bound is linear for square-free graphs excluding any fixed book.
\end{corollary}
\begin{proof}
	Let $H$ be induced on the common neighbors of two vertices. An adjacent pair has no independent $s$-set in $H$, and a nonadjacent pair has no independent $t$-set there. Consequently $F=\overline H$ has clique number less than $d$. The graph $F$ is induced in $\overline G$. Taking the complements of the two forbidden graphs shows that $F$ excludes both $K_t\cup K_2$ and $K_s\cup\overline{K_2}$. Lemma~\ref{lem:ramseyparts} gives at most $c_{m,d}$ parts with no $m$-clique in $F$. Each such part induces a subgraph of $H$ of independence number less than $m$ and order at most $R(m,\omega(G)+1)-1$. Thus $d_2(G)+1\le c_{m,d}R(m,\omega(G)+1)$. Theorem~\ref{thm:codegree} gives the claimed bound.
	
	The elementary Ramsey recursion gives $R(m,k)\le\binom{m+k-2}{m-1}$. For a disconnected excluded block graph attach one new vertex by a bridge to one vertex in each component, as in the proof of Theorem~\ref{main}. An excluded single vertex leaves only the empty graph. Conversely, $\DD_2\subseteq\mathcal A_{s,t}$, so the obstructions of Section~\ref{necessity} still apply, at clique number exactly $r$.
\end{proof}

For ordinary coloring and a forbidden forest $B$, Nguyen and Oum \cite{nguyenoum} bound $\chi$ by a constant multiple of $R(t,\omega+1)$ on all $(B,K_{2,t})$-free graphs. This already gives the upper bound of Corollary~\ref{cor:books} for ordinary coloring when $t\le s$. If every component of $B$ is a broom, their result for a complete multipartite exclusion also applies to the book $K_{1,1,s}$ and gives an upper bound of order $R(s,\omega+1)$ when $s<t$. Here the bound is for $K_r$-free list colorings and permits $B$ to contain triangles.

For many choices of $B$ the bound is sharp up to a constant factor. Write $\alpha(G)$ for the independence number.

\begin{theorem}\label{thm:ramseyprofile}
	Fix $s,t,r\ge2$ and put $m=\min\{s,t\}$ and $d=\max\{s,t\}$. Let $B$ be a connected block graph of order $h$ with $\omega(B)\le r$ and $\alpha(B)\ge m$. Among the $B$-free graphs $G\in\mathcal A_{s,t}$ of clique number less than $k$, the maximum value $M(k)$ of $\chi_r(G)$ satisfies, for every $k\ge2$,
	\[
	\frac{R(m,k)-1}{R(m,r)-1}\ \le\ M(k)\
	\le\ 1+(h-2)c_{m,d}R(m,k).
	\]
	The same bounds hold for the maximum of $\cl_r(G)$.
\end{theorem}
\begin{proof}
	The upper bound follows from Corollary~\ref{cor:books}. For the lower bound choose a graph on $R(m,k)-1$ vertices with independence number less than $m$ and clique number less than $k$. It avoids $B$, $P^{\mathrm{book}}_s$, and $K_{2,t}$, each of which contains an independent $m$-set. In a coloring with no monochromatic $K_r$, each color class has order at most $R(m,r)-1$. Counting vertices proves the lower bound for $\chi_r$ and hence for $\cl_r$.
\end{proof}

For example, let $B$ be the triangle with a private leaf at each vertex. In $\mathcal A_{3,3}$, excluding $B$ gives maximum triangle-free partition number $\Theta(R(3,k))$ below clique number $k$, both for ordinary colors and for lists. The exponential number of maximal cliques that can share an edge in $\mathcal A_{3,3}$ does not affect the bound. Indeed, a complete graph on $2m$ vertices with a perfect matching removed has independence number two and belongs to $\mathcal A_{3,3}$. For $m\ge2$, each edge belongs to $2^{m-2}$ maximal cliques.

\begin{corollary}\label{cor:cliqueoverlap}
	Fix $\lambda\ge1$. Suppose $G$ is square-free and each edge belongs to at most $\lambda$ maximal cliques. If $G$ is nonempty and $B$-free with $B,h,r$ as in Theorem~\ref{thm:codegree}, then
	\[
	\cl_r(G)\le 1+(h-2)\left(1+\max\{\omega(G)-1,\lambda\max\{0,\omega(G)-2\}\}\right).
	\]
	In this ambient class, the equivalence in Corollary~\ref{cor:books} holds with a linear list bound.
\end{corollary}
\begin{proof}
	The common neighborhood of a nonadjacent pair is a clique, since two nonadjacent common neighbors would yield a square. Its order is at most $\omega(G)-1$. Every common neighbor of the ends of an edge belongs to a maximal clique containing that edge. At most $\lambda$ such cliques contribute at most $\omega(G)-2$ vertices each. Apply Theorem~\ref{thm:codegree}. The ambient class is hereditary, since each maximal clique through an edge in an induced subgraph is the intersection of that subgraph with a maximal clique of $G$ through the edge. The negative direction again follows from $\DD_2$, where distinct maximal cliques share at most one vertex.
\end{proof}

Already at $\lambda=2$ this linear bound permits arbitrarily large intersections of maximal cliques. Take two cliques sharing an arbitrary clique, with both differences nonempty and with no edges between the differences. This graph is square-free and has exactly two maximal cliques.

\section{Which single block exclusions give a linear bound?}\label{sec:linearity}
Theorem~\ref{thm:ramseyprofile} gives a superlinear lower bound when $\alpha(B)\ge\min\{s,t\}\ge3$. Even for $\alpha(B)=2$, the answer can depend on the structure of $B$. For a single block exclusion, the distinction is whether its complement contains a cycle. The upper bound below follows by applying Theorem~\ref{thm:codegree} to common neighborhoods. For the lower bound, we apply a classical Ramsey construction to complements.

\begin{theorem}\label{thm:lineardichotomy}
	Fix $r\ge2$ and $s,t\ge3$, and let $B$ be a nonempty block graph with $\omega(B)\le r$. The following statements are equivalent.
	\begin{enumerate}
		\item The complement of $B$ is a forest.
		\item There is a constant $C$ such that $\cl_r(G)\le C\omega(G)$ for every $B$-free $G\in\mathcal A_{s,t}$.
		\item There is a constant $C$ such that $\chi_r(G)\le C\omega(G)$ for every $B$-free $G\in\mathcal A_{s,t}$.
	\end{enumerate}
	If $\overline B$ contains a cycle, then for all sufficiently large $k$ there is a $B$-free $G\in\mathcal A_{s,t}$ with $\omega(G)<k$ and $\chi_r(G)\ge c_r(k/\log k)^{3/2}$ for a constant $c_r>0$.
\end{theorem}

\begin{proof}
	Put $H=\overline B$. A block graph has no induced square, diamond or five-cycle. Hence $H$ has no induced $2K_2$, $K_2\cup\overline{K_2}$ or five-cycle.
	
	Suppose first that $H$ is a forest. If $H$ is edgeless then $B$ is complete and any $B$-free graph is $K_r$-free, giving the conclusion. Otherwise $H$ has exactly one component containing an edge, since two such components would yield $2K_2$. It has at most one isolated vertex since an edge and two isolated vertices are forbidden. Its nontrivial component has diameter at most three, since the end edges of a five-vertex induced path give $2K_2$. A tree of diameter three consists of two adjacent centers, each supporting at least one leaf. If one center has two leaves, these leaves together with an outer edge at the other center give $K_2\cup\overline{K_2}$. Thus the diameter-three case gives $P_4$, which cannot be accompanied by an isolated vertex. In all other cases $H$ is a star or a star together with one isolated vertex.
	
	For each of these possibilities the chromatic number of an $H$-free graph $F$ of clique number $p$ is bounded by a function of $H$ and $p$. We give the details. If $H=K_{1,a}$, every neighborhood has independence number less than $a$ and order less than $R(a,p+1)$. Greedy coloring suffices. If $H=K_{1,a}\cup K_1$ and $F$ contains an induced $K_{1,a}$, every vertex belongs to the open neighborhood of one of its $a+1$ vertices. Otherwise the preceding star bound applies. Induction on $p$ now gives the assertion since the clique number of each open neighborhood is at most $p-1$. Finally suppose $H=P_4$, and consider a connected component of $F$ with a vertex $v$. Each component $D$ outside $N_F[v]$ has a neighbor $u$ of $v$ with a neighbor in $D$. That $u$ is complete to $D$, since an edge of $D$ from a neighbor of $u$ to a nonneighbor would finish an induced four-vertex path starting with $vu$. Thus $D$ and $N_F(v)$ both have clique number at most $p-1$. Induction again yields a bound, since distinct components outside $N_F[v]$ can reuse the same colors. The empty graph starts both inductions.
	
	Let $G\in\mathcal A_{s,t}$ be $B$-free and let $F$ be the complement of the graph induced on any common neighborhood in $G$. It is $H$-free with clique number less than $\max\{s,t\}$, as in Corollary~\ref{cor:books}. A bounded number of stable sets covers $F$, so a bounded number of cliques of order at most $\omega(G)$ covers the common neighborhood. Theorem~\ref{thm:codegree} now gives the second statement, using the connected extension $B^+$ from the proof of Theorem~\ref{main} when $B$ is disconnected. Identical lists give the third.
	
	For the converse, suppose $H$ contains a cycle. Its shortest cycle has length three or four. Indeed, an induced cycle of length at least six contains $2K_2$, and $H$ has no induced five-cycle. We use the classical Ramsey lower bound for the family $\{C_3,C_4\}$ versus $K_k$. For every sufficiently large $k$ there is a graph $F$ of girth at least five with $\alpha(F)<k$ on at least $c(k/\log k)^{3/2}$ vertices, for an absolute constant $c>0$. This is the simultaneous short-cycle form of Spencer's local-lemma bound \cite{spencer}, recorded in \cite[Section~4.2]{radz}. The high-girth construction of Erd{\H o}s \cite{erdosprob} already suffices for the qualitative failure of linearity.
	
	Since $F$ contains neither a triangle nor a four-cycle, it avoids $H$. Its complement $G$ therefore avoids $B$, and $\omega(G)=\alpha(F)<k$. Also $\alpha(G)=\omega(F)\le2$, whereas both the $s$-page book and $K_{2,t}$ contain an independent triple. Thus $G\in\mathcal A_{s,t}$. Every $K_r$-free color class has at most $R(3,r)-1$ vertices, giving $\chi_r(G)\ge |V(F)|/(R(3,r)-1)$. The stated estimate follows, and its superlinear growth rules out the third condition.
\end{proof}

For instance, two triangles meeting in one vertex have independence number two. Their complement contains a four-cycle. Excluding this block graph therefore yields superlinear partition numbers in every $\mathcal A_{s,t}$ with $s,t\ge3$, whereas Proposition~\ref{wind} gives the clique lower bound exactly in the diamond-free class.

\section{The unrestricted Pollyanna question}\label{radsec}
\subsection{A radius-two extension}
Theorem~\ref{main} with $\HH$ empty shows that for every fixed $r$,
graphs in $\DD_2$ of clique number $r$ may require arbitrarily many
$K_r$-free parts. Their ordinary chromatic numbers are then unbounded
at that same clique number. A counterexample to Problem~10.11 must
instead belong to a hereditary $\chi$-bounded class. We show that,
even with this requirement, it suffices to test graphs of radius two.

A clique cutset is a clique whose deletion disconnects a connected
graph. A set $M$ is a module if each vertex outside $M$ is adjacent to
all of $M$ or to none of $M$. A graph is prime if it has no module $M$
with $1<|M|<|V(G)|$.

\begin{proposition}\label{radius}
	The class $\DD_2$ is Pollyanna if and only if, for each hereditary
	$\chi$-bounded class $\FF$, there exists a polynomial $p_\FF$ such
	that $\chi(G)\le p_\FF(\omega(G))$ for every connected prime graph
	$G\in\FF\cap\DD_2$ of radius at most two with no clique cutset.
\end{proposition}
\begin{proof}
	Necessity follows by restriction. For sufficiency, start with a
	connected graph $G\in\DD_2$ on at least two vertices. Add a vertex
	$z$ and, for every $x\in V(G)$, a vertex $u_x$ whose only neighbors
	are $x$ and $z$. Denote the result by $R(G)$. Its vertices are within
	distance two of $z$. Every cycle using a new vertex consists of a path
	$x,u_x,z,u_y,y$ for distinct $x,y$ and a path in $G$ from $y$ to $x$.
	Thus all triangles and all four-cycles are old, so $R(G)\in\DD_2$ and
	$\omega(R(G))=\max\{2,\omega(G)\}$. For any induced subgraph $J$,
	an old coloring from a palette of at least three colors extends by
	giving $z$ any color when present and letting each surviving $u_x$
	avoid the colors of its at most two neighbors. Consequently
	\[
	\chi(J)\le\max\{3,\chi(J[V(G)\cap V(J)])\}.
	\]
	An old edge $xy$ gives the induced five-cycle $x,u_x,z,u_y,y$, so
	$\chi(R(G))=\max\{3,\chi(G)\}$.
	
	Deleting a clique containing $z$ leaves $G$ connected with some
	leaves attached. If the deleted clique avoids $z$, each surviving old
	vertex $x$ reaches $z$ via $u_x$, unless $u_x$ was deleted. In that
	case the clique is the singleton $\{u_x\}$, since both its neighbors
	survive. An old neighbor $y$ of $x$ then gives the path $x,y,u_y,z$.
	All surviving private vertices are adjacent to $z$.
	
	Suppose a module $M$ of size at least two omits $z$. Adjacency to $z$
	forces $M$ to consist entirely of old vertices or entirely of private
	vertices. The partner of either member of a pair in $M$ distinguishes
	that pair, a contradiction. If $z,u_y\in M$, then for each $x\ne y$
	the vertex $u_x$ distinguishes $z$ and $u_y$, so $u_x\in M$. Each old
	vertex $x$ distinguishes $z$ and $u_x$ and hence also belongs to $M$.
	If $z,x\in M$ for an old $x$, choose $y\ne x$. The vertex $u_y$
	distinguishes $z$ and $x$, reducing to the previous case. This proves
	primeness.
	
	Now let $\FF$ have a nondecreasing binding function $f$. Form the
	hereditary closure $\FF'$ of the graphs $R(G)$ for connected
	$G\in\FF\cap\DD_2$ on at least two vertices. The coloring inequality
	above bounds $\chi(J)$ by $\max\{3,f(\omega(J))\}$ for nonempty
	$J\in\FF'$. The hypothesized polynomial for $\FF'$ applies to
	$R(G)$ and therefore bounds $\chi(G)$ in terms of $\omega(G)$.
	For disconnected graphs apply the bound to a component of maximum
	chromatic number, using a nondecreasing polynomial majorant.
	Edgeless graphs satisfy the conclusion directly.
\end{proof}

\subsection{Radius two and large vertex-connectivity}
The private vertices of $R(G)$ have degree two. A finite-plane
construction gives hosts whose vertex-connectivity grows with their
order. Write $\kappa$, $\delta$ and $\Delta$ for vertex-connectivity,
minimum degree and maximum degree.

\begin{theorem}\label{dense-envelope}
	Fix $0<c<1/\sqrt{2}$ and $0<\eta<1$. Every $G\in\DD_2$ is an
	induced subgraph of a prime graph $H\in\DD_2$ of radius two with no
	clique cutset and $\omega(H)=\max\{2,\omega(G)\}$. We may require
	\[
	\kappa(H)=\delta(H)\ge c\sqrt{|V(H)|},\qquad
	\kappa(H)>\omega(H),\qquad \Delta(H)=2\delta(H).
	\]
	Among vertices other than a designated center, the ratio of largest
	to smallest degree is at most $1+\eta$. For every induced subgraph
	$J$ of $H$, every proper coloring on $V(G)\cap V(J)$ from a palette
	of at least four colors extends to $J$. In particular,
	$\chi(J)\le\max\{4,\chi(J[V(G)\cap V(J)])\}$.
\end{theorem}
\begin{proof}
	Write $n=|V(G)|$ and take a prime $q>\max\{n,2\}$, to be chosen
	sufficiently large. The points $(x,y)\in\mathbb F_q^2$ and the
	nonvertical lines $y=ax+b$ form the two parts of a bipartite
	incidence graph. For each column $x$ add a hub adjacent to all points
	of that column, and for each slope $a$ add a hub adjacent to all lines
	of that slope. Add a center $z$ adjacent to all $2q$ hubs.
	
	This graph arises from the incidence graph of the projective plane
	$\mathrm{PG}(2,q)$ by contracting the edge between the vertical point
	at infinity and the line at infinity. The remaining vertical lines
	are the column hubs, and the remaining points at infinity are the
	slope hubs. The projective-plane incidence graph has girth six
	\cite{plane}, so the contracted graph has girth at least five.
	Each affine point and each nonvertical line lies at distance two
	from $z$.
	
	Delete the line vertex $y=0$. Identify the vertices of $G$ with $n$
	distinct points on that line and insert exactly the edges of $G$
	among them. Call these points chosen. No two chosen points have a
	common neighbor before the insertion, since their columns differ and we
	deleted their unique common line. Nor is there a three-edge path
	between them, since line vertices and column hubs together form an
	independent set containing every neighbor of every point before the
	insertion. Thus a triangle or four-cycle using just one inserted edge
	cannot occur. A cycle of length at most four using at least two
	inserted edges and also an unchosen vertex would require a two-edge
	path between chosen points through that vertex, which is equally
	impossible. Consequently all triangles and four-cycles of $H$ lie on
	chosen points. This proves $H\in\DD_2$ and gives the asserted clique
	number. Every surviving point and line is still within distance two
	of $z$.
	
	We show that deleting any set $S$ of fewer than $q$ vertices leaves
	$H$ connected. For distinct surviving points $p,p'$, fix a column
	containing neither. For each of its $q$ points $t$, let $L$ be the
	line $pt$ and $L'$ the line $tp'$. Both lines are nonvertical. Use
	the path $p,L,t,L',p'$ when $L\ne L'$, and the path $p,L,p'$ when
	$L=L'$. These routes are internally disjoint, since each line used meets
	the fixed column only at its indexing point $t$. The deletion of the
	horizontal line $y=0$ discards at most the route indexed by its
	point on that column. There is one more path using the common column
	hub if $p,p'$ share a column, or using their two column hubs and $z$
	otherwise. This gives at least $q$ internally disjoint paths in $H$,
	so $S$ leaves every surviving point in one component.
	
	Each surviving line and each surviving column hub has a surviving
	point neighbor. If $z$ survives, it has a surviving column hub.
	Every surviving nonzero-slope hub has a surviving line neighbor.
	The zero-slope hub has $q-1$ line neighbors in $H$. If all of them
	are deleted, then $z$ survives and joins that hub to the same
	component. This proves $\kappa(H)\ge q$.
	
	The graph has $2q^2+2q$ vertices. The zero-slope hub has degree $q$.
	Every unchosen point on $y=0$ also has degree $q$, and every chosen
	point $v$ has degree $q+d_G(v)$. All other vertices apart from $z$
	have degree $q+1$. The center has degree $2q$. Thus
	$\kappa(H)=\delta(H)=q$ and $\Delta(H)=2q$. In particular $H$ has
	no universal vertex, so its radius is exactly two. As $q$ grows,
	$q/\sqrt{2q^2+2q}$ tends to $1/\sqrt2$, and the noncentral degree
	ratio is at most $1+\max\{1,n-1\}/q$. Choosing $q$ large enough
	gives the desired inequalities. Since $q>\max\{n,2\}$, the
	connectivity exceeds $\omega(H)$, so $H$ has no clique cutset.
	
	Suppose $M$ is a proper module of size at least two. Its external
	neighborhood $X$ is nonempty and complete to $M$. If $M$ contains a
	nonedge, that pair has at most one common neighbor by
	Lemma~\ref{local}, so $|X|=1$. If $M$ is a clique, then $X$ is a
	clique, since two nonadjacent vertices in $X$ would form a diamond
	with an edge of $M$. In either case $X$ is a clique. As $X$ cannot
	be a cutset, $M\cup X=V(H)$. This would make $H$ complete in the
	second case and would give it a universal vertex in the first.
	Hence $H$ is prime.
	
	Finally, consider an induced subgraph $J$ and a proper coloring of
	its chosen points. Select four colors $1,2,3,4$ from the palette.
	Assign color $1$ to the center and the unchosen points in $J$, and
	color $4$ to its slope hubs. The remaining vertices are line vertices
	and column hubs. They form an independent set, and each sees at most
	one chosen point. Color each with $2$ or $3$ while avoiding the color
	of that point if it belongs to $J$. This extends every prescribed
	coloring as claimed.
\end{proof}

\begin{corollary}\label{cor:dense-radius}
	Fix $0<c<1/\sqrt{2}$. The class $\DD_2$ is Pollyanna if and only if,
	for each hereditary $\chi$-bounded class $\FF$, there is a polynomial
	bound in $\omega(H)$ on $\chi(H)$ for its prime members $H\in\DD_2$
	of radius two with no clique cutset and
	$\kappa(H)\ge c\sqrt{|V(H)|}$.
\end{corollary}
\begin{proof}
	Necessity follows by restriction. For sufficiency, let $\FF$ have
	nondecreasing binding function $f$. For every member $G$ of
	$\FF\cap\DD_2$, choose a host from Theorem~\ref{dense-envelope}, and
	let $\FF'$ be the hereditary closure of all these hosts. For every
	nonempty $J\in\FF'$ the coloring extension gives
	$\chi(J)\le\max\{4,f(\omega(J))\}$. Thus the assumed polynomial
	for $\FF'$ applies to each host $H$. Since $G$ is induced in $H$
	and $\omega(H)=\max\{2,\omega(G)\}$, it bounds $\chi(G)$ as well.
	A nondecreasing polynomial majorant and the constant bound on
	edgeless graphs give the required polynomial in $\omega(G)$.
\end{proof}

For bounded clique number, the square-root order of connectivity is
best possible. Let $v$ have minimum degree $\delta$ in a nonempty
$N$-vertex graph in $\DD_2$ with clique number $w$. Each neighbor
of $v$ has at most $w-2$ neighbors in $N(v)$ by Lemma~\ref{local},
and hence at least $\delta-w+1$ neighbors outside $N[v]$. The latter
sets are disjoint because a vertex outside $N[v]$ has at most one
common neighbor with $v$. Counting the vertices thus gives
$N\ge1+\delta(\delta-w+2)$ and $\kappa=O(\sqrt N+w)$.

\section{Further questions}
Every hereditary $\chi$-bounded subclass of $\DD_2$ that omits a fixed block graph has a linear binding function. Thus a negative answer to Problem~10.11 would require a hereditary $\chi$-bounded class containing every finite block graph. Corollary~\ref{cor:dense-radius} permits the graphs violating successive polynomial bounds to be chosen prime and of radius two, with connectivity of order at least the square root of their order. The hereditary closure must still be $\chi$-bounded. The unrestricted question remains open.

For chain exclusions, the first case left by Theorem~\ref{fourchainexact} is quite specific. Let $r\ge3$. Does a square- and diamond-free graph with no induced chain of five $r$-cliques always attain the clique lower bound for $\cl_r$? The theorem proves equality if induced five-cycles are also forbidden, and Theorem~\ref{thm:local-list-budget} bounds the gap even when five-cycles occur. More generally, what is the order of the largest possible gap as the length $\ell$ of the excluded chain tends to infinity for fixed $r$? Corollary~\ref{prop:chain-growth} gives a polynomial lower bound up to a logarithmic factor, while the upper bound in Section~\ref{sec:local-lists} is linear in $\ell$.

A related question concerns branching. The local estimate gives a bounded additive error as soon as every vertex of the forbidden block graph belongs to at most two blocks. Which connected block graphs $B$ with a vertex in three or more blocks also force a bounded difference between $\cl_r(G)$ and $\lceil\omega(G)/(r-1)\rceil$ in $\DD_2$, for $r\ge\max\{3,\omega(B)\}$?

\bibliographystyle{plain}
\bibliography{CP_ref}

@article{ccdo,
 author={Maria Chudnovsky and Linda Cook and James Davies and Oum, Sang-il},
 title={Reuniting {$\chi$}-boundedness with polynomial {$\chi$}-boundedness},
 journal={J. Combin. Theory Ser. B},volume={176},pages={30--73},year={2026},
 doi={10.1016/j.jctb.2025.08.002}
}

@phdthesis{chaniotis,
 author={Aristotelis Chaniotis},title={Preserving and Generalizing {$\chi$}-boundedness},
 school={University of Waterloo},year={2025},
 url={https://uwspace.uwaterloo.ca/items/26df24d4-8ee7-4bab-9975-be038b27d919}
}

@article{eh,
 author={Paul Erd{\H o}s and Andr{\'a}s Hajnal},
 title={On chromatic number of graphs and set-systems},
 journal={Acta Math. Acad. Sci. Hungar.},volume={17},pages={61--99},year={1966},
 doi={10.1007/BF02020444}
}

@article{chenxu,
 author={Ran Chen and Baogang Xu},title={Structure and linear-{Pollyanna} for some square-free graphs},
 journal={Discrete Math.},volume={349},number={6},pages={114979},year={2026},
 doi={10.1016/j.disc.2026.114979}
}

@misc{nguyenoum,
 author={Tung Nguyen and Oum, Sang-il},title={{Ramsey}-type {$\chi$}-bounds for {$\chi$}-bounded graph classes},
 year={2026},howpublished={arXiv:2605.08848},doi={10.48550/arXiv.2605.08848}
}

@misc{rahimi,
 author={Narjes Rahimi and D. A. Mojdeh},
 title={{Pollyanna} and polynomially {$\chi$}-bounded graph classes},
 year={2026},howpublished={arXiv:2602.14542},doi={10.48550/arXiv.2602.14542}
}

@misc{choidet,
  author = {Myungho Choi and Hyemin Kwon and Boram Park},
  title = {Det-extremal cubic graphs and the total domatic number},
  year = {2026},
  note = {arXiv:2609.33902},
  doi = {10.48550/arXiv.2609.33902}
}

@article{cherkashindeg,
  author = {Danila Cherkashin and Alexey Gordeev},
  title = {On list chromatic numbers of 2-colorable hypergraphs},
  journal = {Proceedings of the Moscow Institute of Physics and Technology},
  volume = {14},
  number = {1},
  pages = {49--57},
  year = {2022},
  doi = {10.53815/20726759_2022_14_1_49}
}

@misc{wangwu,
 author={Hongyang Wang and Rong Wu},
 title={Optimal {$K_t$}-free list colorings and the {Pollyanna} property of graphs with no triangular wheel},
 year={2026},howpublished={arXiv:2610.35225},doi={10.48550/arXiv.2610.35225}
}

@article{erdosprob,
 author={Paul Erd{\H o}s},title={Graph theory and probability},
 journal={Canad. J. Math.},volume={11},pages={34--38},year={1959},
 doi={10.4153/CJM-1959-003-9}
}

@article{brown,
 author={Brown, J. I. and Corneil, D. G.}, title={On generalized graph colorings},
 journal={J. Graph Theory},volume={11},pages={87--99},year={1987},doi={10.1002/jgt.3190110113}
}

@article{borowiecki,
 author={Mieczys{\l}aw Borowiecki and Ewa Drgas-Burchardt and Peter Mih{\'o}k},
 title={Generalized list colourings of graphs}, journal={Discuss. Math. Graph Theory},
 volume={15},pages={185--193},year={1995},doi={10.7151/dmgt.1016}
}

@article{fox,
 author={Jacob Fox and Rajko Nenadov and Huy Tuan Pham},
 title={The largest subgraph without a forbidden induced subgraph},
 journal={Combinatorica},volume={45},pages={60},year={2025},doi={10.1007/s00493-025-00190-y}
}

@article{bougeret,
 author={Marin Bougeret and Pascal Ochem},
 title={The complexity of partitioning into disjoint cliques and a triangle-free graph},
 journal={Discrete Appl. Math.},volume={217},pages={438--445},year={2017},doi={10.1016/j.dam.2016.10.004}
}

@article{fouquet,
 author={Jean-Luc Fouquet and Vassilis Giakoumakis and Fr{\'e}d{\'e}ric Maire and Henri Thuillier},
 title={On graphs without {$P_5$} and {$\overline{P_5}$}},
 journal={Discrete Math.},volume={146},pages={33--44},year={1995},doi={10.1016/0012-365X(94)00155-X}
}

@article{hilton,
 author={Hilton, A. J. W. and Slivnik, T. and Stirling, D. S. G.},
 title={Aspects of edge list-colourings}, journal={Discrete Math.},volume={231},pages={253--264},year={2001},doi={10.1016/S0012-365X(00)00322-8}
}

@article{wagon,
 author={Stanley Wagon},title={A bound on the chromatic number of graphs without certain induced subgraphs},
 journal={J. Combin. Theory Ser. B},volume={29},pages={345--346},year={1980},doi={10.1016/0095-8956(80)90093-3}
}

@article{spencer,
 author={Joel Spencer},title={Asymptotic lower bounds for {Ramsey} functions},
 journal={Discrete Math.},volume={20},pages={69--76},year={1977},doi={10.1016/0012-365X(77)90044-9}
}

@article{radz,
 author={Stanis{\l}aw P. Radziszowski},title={Small {Ramsey} numbers},
 journal={Electron. J. Combin.},volume={DS1},year={2026},note={Revision 18},doi={10.37236/21}
}

@article{plane,
 author={C. Balbuena},title={Incidence matrices of projective planes and of some regular bipartite graphs of girth 6 with few vertices},
 journal={SIAM J. Discrete Math.},volume={22},pages={1351--1363},year={2008},doi={10.1137/070688225}
}

@incollection{erdoslovasz,
 author={Paul Erd{\H o}s and L{\'a}szl{\'o} Lov{\'a}sz},
 title={Problems and results on 3-chromatic hypergraphs and some related questions},
 booktitle={Infinite and Finite Sets},series={Colloq. Math. Soc. J{\'a}nos Bolyai},
 volume={10},publisher={North-Holland},year={1975},pages={609--627}
}

@article{bfm,
 author={Tom Bohman and Alan Frieze and Dhruv Mubayi},title={Coloring {$H$}-free hypergraphs},
 journal={Random Structures Algorithms},volume={36},pages={11--25},year={2010},
 doi={10.1002/rsa.20298}
}
         
\end{document}